\documentclass[hidelinks,onefignum,onetabnum,nohypdvips]{siamart251216}
\usepackage{comment}
\usepackage{amsmath,amssymb,bm,placeins}
\usepackage{algpseudocode}
\graphicspath{{figures/}}

\newcommand{\dd}{\,\mathrm{d}}
\newcommand{\ii}{\mathrm{i}}

\DeclareMathOperator{\erf}{erf} \DeclareMathOperator{\erfc}{erfc}      
\newsiamremark{remark}{Remark}

\title{A Fast Conservative Stochastic Particle Method for the Free-Space Landau Equation}

\author{Yue Zhao\thanks{Department of Computational Mathematics, Science and Engineering, Michigan State University, East Lansing, MI 48824, USA (\email{zhaoyu14@msu.edu}).}
\and Shilin Dou\thanks{Department of Computational Mathematics, Science and Engineering, Michigan State University, East Lansing, MI 48824, USA (\email{doushili@msu.edu}).} 
\and Huan Lei\thanks{Department of Computational Mathematics, Science and Engineering, and Department of Statistics and Probability, Michigan State University, East Lansing, MI 48824, USA (\email{leihuan@msu.edu}).}}

\headers{Conservative Particle Ewald Method for Landau}{Y. Zhao, S. Dou, and H. Lei}

\begin{document}

\maketitle

\begin{abstract}
We develop a fast conservative stochastic particle method for the spatially homogeneous Coulomb Landau equation. 
The method builds on the stochastic particle formulation of Fu et al. \cite{fu2025energy} and 
retains all particle-pair contributions to the drift and covariance matrix.
By exploiting the dense block graph-Laplacian structure of the covariance matrix and the potential representations of the drift and the diffusion tensor, we construct a free-space tensor Ewald--PPPM evaluator for both terms, as well as an efficient covariance matrix--vector product action that further enables matrix-free, preconditioned range-start Lanczos sampling of the correlated noise.
A curvature-corrected rank-two Cayley update preserves total momentum and kinetic energy pathwise. 
With $\mathcal{O}(N)$ grid points and bounded Lanczos iteration and neighboring particle number, the method achieves $\mathcal{O}(N\log N)$ cost per step. 
The weak-error estimate yields first-order temporal accuracy under proper regularity assumptions and consistent sampling tolerances. 
Numerical experiments of non-equilibrium relaxation processes show the computational efficiency and accuracy of the present method.

\end{abstract}



\section{Introduction}
\label{sec:introduction}

Kinetic theory characterizes the reduced dynamics of many-particle systems through the evolution of the one-particle distribution function, with collision operators modeling unresolved microscopic interactions. 
In weakly coupled plasmas, the Landau collision operator accounts for cumulative small-angle Coulomb scattering and has a nonlinear Fokker--Planck form \cite{landau1937kinetic,rosenbluth1957fokker}.
The resulting dynamics describes the collisional relaxation while conserving mass, momentum, and kinetic energy and satisfying the H-theorem.

Numerical evaluation of the Landau collision operator is challenging due to its nonlinear, nonlocal dependence on the velocity distribution, as well as the structural constraints imposed by the conservation laws and entropy dissipation. 
Substantial effort has been devoted to developing accurate and efficient grid-based methods for the Landau equation. 
Conservative finite-element discretizations \cite{adams2017landau,kraus2017metriplectic} enforce collision invariants through weak formulations, while entropy-based schemes \cite{degond1994entropy,buet1997fast,buet1999analysis} are designed to preserve conservation laws and entropy dissipation. 
Fast Fourier spectral methods \cite{pareschi2000fast} exploit the convolution structure of the collision operator, and conservative spectral schemes \cite{zhang2017conservative} enforce the collision invariants in the spectral approximation. 
Multipole expansions \cite{lemou1998multipole} accelerate the evaluation of nonlocal interactions, while Rosenbluth-potential methods \cite{taitano2015mass} reformulate collision integrals as Poisson equations and enable efficient implicit solvers.

Particle methods provide an alternative representation of the evolving velocity distribution without requiring a fixed velocity-space grid.
The deterministic particle formulation \cite{carrillo2020particle} preserves conservation laws and the regularized entropy dissipation, with the extension \cite{carrillo2022random} of reducing computational cost based on the random-batch method \cite{jin2020random}.
Discrete-gradient schemes \cite{hirvijoki2021structure,hu2025discretegradient,finn2026structure} preserve these properties at the fully discrete level. 
Recent studies further proposed score-based \cite{ilin2025transport} and implicit Jordan--Kinderlehrer--Otto variational schemes \cite{huang2026jko}, with an asymptotic-preserving extension for stiff collisions \cite{huang2026asymptotic}.
The fast spectral particle method \cite{borghi2026fast} exploits the nonuniform FFTs for efficient evaluation of the collision flux.

Stochastic methods exploit efficient Monte Carlo sampling of binary collision events \cite{takizuka1977binary,nanbu1997theory,bobylev2000theory,dimarco2010direct} and the Langevin forms of velocity-dependent drift and diffusion \cite{cadjan1999langevin,lemons2009small} based on the Fokker-Planck structure. 
A central challenge lies in preserving the conservation structure for the finite-$N$ particle system while enabling efficient and scalable evaluation. 
In particular, the standard Langevin form with independent noise does not preserve the pathwise total momentum and energy. 
Notably, Du et al. use spherical-Brownian methods \cite{du2025structure} to impose collisional diffusion based on random particle pairing \cite{du2024collision} with $\mathcal{O}(N)$ cost. 
While each pair preserves the momentum and energy, the instantaneous drift and diffusion recover their consistent $N$-particle forms only in expectation.
Recently, Fu et al proposed a conservative pairwise form \cite{fu2025energy} of a full covariance matrix that represents correlated particle increments over all pairs. 
The resulting dynamics retains consistent drift and diffusion and conserves pathwise momentum and energy for finite $N$.
Despite the structure-preserving features, direct evaluation of the drift and the generation of correlated noise requires $\mathcal{O}(N^2)$ cost. 
This imposes an essential challenge for large-scale simulations.

In this work, we develop a fast conservative stochastic particle (FCSP) method for the spatially homogeneous Landau equation that retains the full drift and covariance coupling form \cite{fu2025energy}.
A key observation is that the covariance matrix has a dense graph-Laplacian structure, with diagonal blocks reproducing the empirical diffusion tensors and off-diagonal blocks encoding correlations between particle velocity increments. 
Its matrix-vector product action 
therefore takes a tensor-kernel convolution structure.
By exploiting this structure and 
using the gradient and Hessian representations of the drift and diffusion tensor,
we construct a free-space tensor Ewald--PPPM evaluator based on the Ewald \cite{ewald1921berechnung,jin2021random,liang2022superscalability} and Hasimoto \cite{hasimoto1959periodic} kernel splitting with their free-space formulations \cite{afKlinteberg2017free} and particle--mesh methods 
\cite{deserno1998meshI,deserno1998meshII}. 
Short-range neighbor summations and long-range Fourier convolutions on a padded grid provide a unified efficient evaluation of the drift, diffusion tensor, and covariance matrix actions.
Preconditioned range-start Lanczos sampling \cite{chow2014preconditioned,fiore2017rapid} generates correlated noise without assembling the dense covariance matrix. 
Furthermore, we developed a structure-preserving time discretization based on a curvature-corrected Cayley update that requires only a $2\times2$ linear solve.
With $\mathcal{O}(N)$ grid points and bounded Lanczos iterations, the resulting algorithm achieves $\mathcal{O}(N\log N)$ cost per step.

We prove exact discrete conservation and derive a fixed-$N$ weak-error estimate under the stated smoothness and backward-equation regularity assumptions, which yields a first-order weak accuracy with the consistent tolerances of the drift, covariance, and the noise samples. 
Numerical experiments of various relaxation benchmarks assess conservation, temporal convergence, and particle-number dependence with independent Landau references. 
Performance measurements verify $\mathcal{O}(N \log N)$ computational scaling and comparisons with full-interaction, fixed-group, and random-pairing methods assess the accuracy and efficiency of the present method.

The remainder of this paper is organized as follows.
\Cref{sec:landau} presents the conservative particle formulation and its covariance structure.
\Cref{sec:EwaldPPPM} develops the free-space Ewald--PPPM evaluator and the associated error estimates.
\Cref{sec:conservative-cayley} introduces Lanczos sampling and the conservative Cayley integrator and establishes their consistency and conservation properties.
Numerical results are reported in \Cref{sec:numerical}, followed by concluding remarks in \Cref{sec:conclusion}.

\section{Landau Equation and Conservative Particle Formulation}
\label{sec:landau}

We consider the spatially homogeneous, single-species Coulomb Landau equation in three velocity dimensions.
For a probability density $f(t,\bm{v})$, its Fokker--Planck form is
\begin{equation}\label{eq:fokker-planck}
	\partial_{t} f = -\nabla_{\bm{v}} \cdot (\bm{A}[f] f) + \frac{1}{2} \nabla_{\bm{v}} \nabla_{\bm{v}} : (\bm{D}[f] f),
\end{equation}
where the diffusion $\bm{D}[f]$ and advection $\bm{A}[f]$ terms are
\begin{equation}\label{eq:diff-adv}
	\begin{aligned}
    \bm{D}[f](\bm{v}) =& \int_{\mathbb{R}^{3}} \bm{U}(\bm{v}-\bm{v}') f(\bm{v}') \dd \bm{v}', 
    & \bm{U}(\bm{u}) =& \frac{1}{u} \left(\bm{I} - \frac{\bm{u} \bm{u}^{T}}{u^{2}}\right) = \nabla\nabla u, \\
    \bm{A}[f](\bm{v}) =& \int_{\mathbb{R}^{3}} \bm{K}(\bm{v} - \bm{v}') f(\bm{v}') \dd \bm{v'}, 
    & \bm{K}(\bm{u}) =& -\frac{2 \bm{u}}{u^{3}} = 2 \nabla \frac{1}{u},
\end{aligned}
\end{equation}
where $\bm{u} = \bm{v} - \bm{v}'$, $u=|\bm{u}|$, and the kernels satisfy $\bm{K}(\bm{u}) = \nabla_{\bm{u}} \cdot \bm{U}(\bm{u})$.

The Fokker-Planck equation \cref{eq:fokker-planck} can be formally interpreted as the forward Kolmogorov equation of a McKean-Vlasov process with drift $\bm{A}[f]$ and diffusion tensor $\bm{D}[f]$ \cite{fournier2009particle}.
The distribution function $f$ can be approximated by the equally weighted empirical measure
\begin{equation}\label{eq:particle-measure}
	f^{N}(\bm{v}) = \frac{1}{N} \sum_{i=1}^{N} \delta(\bm{v} - \bm{v}_{i}) .
\end{equation}

Denote $V=(\bm{v}_{1}^{T},\ldots,\bm{v}_{N}^{T})^{T}\in\mathbb{R}^{3N}$ as stacked velocities, $A=(\bm{A}_{1}^{T},\ldots,\bm{A}_{N}^{T})^{T}\in\mathbb{R}^{3N}$ as the drift, and $C\in\mathbb{R}^{3N\times3N}$ as the covariance, with $\bm{u}_{ij}=\bm{v}_{i}-\bm{v}_{j}$.
Using the empirical coefficients and a conservative pairwise coupling \cite{fournier2017kac,fu2025energy}, we define the It\^o particle system that preserves total momentum and kinetic energy pathwise 
\begin{equation}\label{eq:particle-sde}
    \dd V = A(V) \, \dd t + C(V)^{1/2} \, \dd W ,
\end{equation}
where $W$ is a standard Wiener process in $\mathbb{R}^{3N}$ and
\begin{equation}\label{eq:particle-ADC}
	\begin{aligned}
		\bm{A}_{i} &= \frac{1}{N}\sum_{j\ne i}\bm{K}(\bm{u}_{ij}),
		\qquad
		\bm{D}_{i} = \frac{1}{N}\sum_{j\ne i}\bm{U}(\bm{u}_{ij}), \\
		C_{ii} &= \bm{D}_{i},
		\qquad
		C_{ij} = -\frac{1}{N}\bm{U}(\bm{u}_{ij}),
		\qquad
		i\ne j.
	\end{aligned}
\end{equation}
The covariance has a block graph-Laplacian structure, with diagonal blocks reproducing the empirical diffusion tensors and off-diagonal blocks introducing correlations.

\begin{proposition}[Particle consistency and conservation]
\label{prop:particle-consistency-conservation}
For a configuration with distinct particle velocities, $C(V)$ defined by \eqref{eq:particle-ADC} is symmetric positive semi-definite.
For a smooth test function $\varphi$, define the additive observable
\begin{equation}\label{eq:additive-observable}
	F_{\varphi}(V) = \frac{1}{N}\sum_{i=1}^{N}\varphi(\bm{v}_{i}).
\end{equation}
The generator $\mathcal{L}$ of \eqref{eq:particle-sde} applied to $F_{\varphi}$ in \eqref{eq:additive-observable} satisfies
\begin{equation}\label{eq:additive-generator}
    \mathcal{L} F_{\varphi}(V) = \frac{1}{N} \sum_{i=1}^{N} \left[ \bm{A}_{i} \cdot \nabla \varphi(\bm{v}_{i}) + \frac{1}{2} \bm{D}_{i} : \nabla^{2} \varphi(\bm{v}_{i}) \right] .
\end{equation}
Every solution of \eqref{eq:particle-sde} preserves the empirical momentum $\bm{P}^{N}=N^{-1}\sum_{i=1}^{N}\bm{v}_{i}$ and kinetic energy $E^{N}=(2N)^{-1}V^{T}V$ pathwise while the coefficients remain well defined.

\end{proposition}

\begin{proof}
For $X = ((\bm{x}_{1})^{T},\ldots,(\bm{x}_{N})^{T})^{T}$,
\begin{equation}
	X^{T} C X = \frac{1}{N}\sum_{i<j} (\bm{x}_{i}-\bm{x}_{j})^{T} \bm{U}(\bm{u}_{ij}) (\bm{x}_{i}-\bm{x}_{j}) \ge 0.
\end{equation}
Since $\nabla_{i}F_{\varphi}=N^{-1}\nabla\varphi(\bm{v}_{i})$ and the mixed Hessian blocks vanish for $i\ne j$, only the diagonal covariance blocks $C_{ii}=\bm{D}_{i}$ contribute to the second-order term in \eqref{eq:additive-generator}.

Let $T_{\alpha} = \boldsymbol{1}_{N} \otimes \bm{e}_{\alpha}$ for $\alpha = 1,2,3$.
The graph-Laplacian structure of $C$, $\bm{U}(\bm{u})\bm{u}=\bm{0}$, and the oddness of $\bm{K}$ give
\begin{equation}\label{eq:C-nullspaces}
	CT_{\alpha}=0,
	\qquad
	CV=0,
	\qquad
	T_{\alpha}^{T} A=0.
\end{equation}

Applying It\^o's formula to $P_{\alpha}^{N}$ and $E^{N}$ yields
\begin{equation}
\begin{aligned}
    \dd P_{\alpha}^{N} =& \dd \left( \frac{1}{N} T_{\alpha}^{T} V \right) = \frac{1}{N} T_{\alpha}^{T} A \dd t + \frac{1}{N} T_{\alpha}^{T} C^{1/2} \dd W = 0 , \\
    \dd E^{N} =& \frac{1}{N} \left( V^{T} A + \frac{1}{2} \operatorname{tr} C \right) \dd t + \frac{1}{N} V^{T} C^{1/2} \dd W = 0 ,
\end{aligned}
\end{equation}
where $CV = 0$ implies $V^{T} C^{1/2}=0$ since $C$ is positive semi-definite, and pairing $(i,j)$ and $(j,i)$ contributions gives
\begin{equation}
    V^{T} A + \frac{1}{2} \operatorname{tr} C = \frac{1}{N} \sum_{i<j} \left[ \bm{u}_{ij} \cdot \bm{K}(\bm{u}_{ij}) + \operatorname{tr} \bm{U}(\bm{u}_{ij}) \right] = 0.
\end{equation}
\end{proof}

\begin{remark}[Block-diagonal covariance]
\label{rem:diagonal-covariance}
Replacing $C$ by the diagonal form $C_{\mathrm{diag}} = \operatorname{diag}(\bm{D}_{1},\ldots,\bm{D}_{N})$ retains the generator identity for additive observables in \eqref{eq:additive-generator}, but introduces nonzero martingale increments in momentum and energy,
\[
\dd P_{\alpha}^{N} =\frac{1}{N} T_{\alpha}^{T} C_{\mathrm{diag}}^{1/2} \dd W,
\qquad
\dd E^{N} = \frac{1}{N} V^{T} C_{\mathrm{diag}}^{1/2} \dd W.
\]

\end{remark}

Advancing \eqref{eq:particle-sde} requires the evaluation of particle drift and diffusion tensors and the generation of correlated noise, together with a conservative time discretization.
Direct coefficient sums cost $\mathcal{O}(N^{2})$ operations, while explicitly storing the dense $3N\times3N$ covariance requires $\mathcal{O}(N^{2})$ memory and computing its square root by eigen-decomposition costs $\mathcal{O}(N^{3})$ operations.
 Pairwise noise factorization avoids dense square root, but still requires $\mathcal{O}(N^{2})$ work per step \cite{fu2025energy}.

The particle drift and diffusion tensor computations and the covariance matrix–vector product action share a kernel-sum structure.
For source blocks $X=(\bm{x}_{1},\ldots,\bm{x}_{N})$, define
% compatible with $G$
\begin{equation}\label{eq:general-summation}
	\mathcal{S}_{G}[X]_{i} = \frac{1}{N}\sum_{j\ne i} G(\bm{u}_{ij})\bm{x}_{j},
	\qquad
	G\in\{\bm{K},\bm{U}\}.
\end{equation}
Scalar unit sources give $\bm{A}_{i}=\mathcal{S}_{\bm{K}}[1]_{i}$, and identity matrix sources give $\bm{D}_{i} = \mathcal{S}_{\bm{U}}[\bm{I}]_{i}$.
For vector sources, the covariance action is
\begin{equation}\label{eq:pair-covariance-action}
	(CX)_{i} = \frac{1}{N}\sum_{j\ne i} \bm{U}(\bm{u}_{ij})(\bm{x}_{i}-\bm{x}_{j}) 
    = \bm{D}_{i}\bm{x}_{i} - \mathcal{S}_{\bm{U}}[X]_{i}.
\end{equation}
At a fixed configuration, the diffusion blocks $\bm{D}_{i}$ are computed once, so that each subsequent covariance action requires one tensor-kernel sum and $\mathcal{O}(N)$ local block operations.
\Cref{sec:EwaldPPPM} develops a fast evaluator for these kernel sums, providing matrix-free covariance actions for Lanczos noise sampling in \Cref{sec:conservative-cayley}, with a curvature-corrected drift in a conservative Cayley update.

\section{Free-Space Ewald-PPPM Evaluation}
\label{sec:EwaldPPPM}
We accelerate \eqref{eq:general-summation} by splitting each kernel into a localized short-range part and a smooth long-range part, evaluated by neighbor sums and FFT-based convolutions on a padded velocity mesh, respectively.
A unified error analysis for $\mathcal{S}_{G}[X]$ controls the resulting drift, diffusion tensors, and covariance actions and guides the selection of numerical parameters.

\subsection{Kernel splitting and free-space truncation}
\label{subsec:diffusion-evaluation}
\label{subsec:advection-evaluation}

For $u=|\bm{u}|>0$, define $\bm{P}=\bm{u}\bm{u}^{T}/u^{2}$ and $\bm{Q}=\bm{I}-\bm{P}$. For the diffusion kernel, 
we exploit its potential form $\bm U(\bm u) = u^{-1}\bm Q = \nabla\nabla u$. 
The Hasimoto potential splitting \cite{hasimoto1959periodic,afKlinteberg2017free}
\begin{equation}\label{eq:optimal-phi}
	\phi_{L}(u) = u\operatorname{erf}(\mu u) + \frac{e^{-\mu^{2}u^{2}}}{\sqrt{\pi}\mu},
	\qquad
	\phi_{S}(u)=u-\phi_{L}(u),
	\qquad
	\mu>0,
\end{equation}
gives $\bm{U}=\bm{U}_{L}+\bm{U}_{S}$ through radial differentiation, i.e., 
\begin{equation}\label{eq:U-diff}
    \bm{U}_{L}(\bm{u}) = \frac{\operatorname{erf}(\mu u)}{u}\bm{Q} + \frac{2\mu}{\sqrt{\pi}}e^{-\mu^{2}u^{2}}\bm{P}, \quad
    \bm{U}_{S}(\bm{u}) = \frac{\operatorname{erfc}(\mu u)}{u}\bm{Q} - \frac{2\mu}{\sqrt{\pi}}e^{-\mu^{2}u^{2}}\bm{P}.
\end{equation}
The drift splitting $\bm{K}=\bm{K}_{L}+\bm{K}_{S}$ follows from $2\nabla_{\bm{u}}(u^{-1})$ in \cref{eq:diff-adv}, which gives
\begin{equation}\label{eq:K-adv}
	\begin{aligned}
		\bm{K}_{L}(\bm{u}) &= 2 \nabla_{\bm{u}} \frac{\erf(\mu u)}{u}
        = \left[ \frac{4\mu}{\sqrt{\pi}u}e^{-\mu^{2}u^{2}} -\frac{2\operatorname{erf}(\mu u)}{u^{2}} \right]\frac{\bm{u}}{u}, \\
		\bm{K}_{S}(\bm{u}) &= 2 \nabla_{\bm{u}} \frac{\erfc(\mu u)}{u}
        = \left[ -\frac{4\mu}{\sqrt{\pi}u}e^{-\mu^{2}u^{2}} -\frac{2\operatorname{erfc}(\mu u)}{u^{2}} \right]\frac{\bm{u}}{u}.
	\end{aligned}
\end{equation}
Both short-range kernels decay at a Gaussian rate in $\mu u$, while the long-range kernels are smooth at the origin.

Assume that all particle velocities lie in $\Omega=[-L,L]^{3}$ throughout the evolution.
Choose $R_{1}>R_{0}>2\sqrt{3}L$ and define the smooth taper
\begin{equation}\label{eq:gevrey-taper}
	\vartheta(u) = \frac{\rho(1-t)}{\rho(t)+\rho(1-t)},
	\qquad
	t=\frac{u-R_{0}}{R_{1}-R_{0}},
	\qquad
	\rho(t)=
	\begin{cases}
		e^{-1/t}, & t>0, \\
		0, & t\le0.
	\end{cases}
\end{equation}
For $G\in\{\bm{K},\bm{U}\}$, set $G_{\vartheta}(\bm{u})=\vartheta(u)G_{L}(\bm{u})$.
The taper equals one for $u\le R_{0}$ and vanishes for $u\ge R_{1}$, so $G_{\vartheta}=G_{L}$ at every particle separation.
Using a cutoff $u_{c}>0$ for the rapidly decaying short-range kernels, we approximate \eqref{eq:general-summation} by
\begin{equation}\label{eq:general-sum-splitting}
	\begin{aligned}
		\mathcal{S}_{G}[X]_{i} &= \frac{1}{N}\sum_{j\ne i} G_{S}(\bm{u}_{ij})\bm{x}_{j} + \frac{1}{N}\sum_{j\ne i} G_{\vartheta}(\bm{u}_{ij})\bm{x}_{j} \\
		&\approx \frac{1}{N}\sum_{j\ne i, ~ u_{ij}\le u_{c}} G_{S}(\bm{u}_{ij})\bm{x}_{j} + \frac{1}{N}\sum_{j\ne i} G_{\vartheta}(\bm{u}_{ij})\bm{x}_{j}.
	\end{aligned}
\end{equation}
The cutoff error is estimated in \Cref{sec:error}, while the long-range sum is evaluated by the particle--mesh method below.

\subsection{Unified particle--mesh evaluation}
\label{subsec:diffusion-pppm}

For the source density $m_{X}(\bm{v})=N^{-1}\sum_{j=1}^{N}\bm{x}_{j}\delta(\bm{v}-\bm{v}_{j})$, the long-range sum in \eqref{eq:general-sum-splitting} is obtained by $(G_{\vartheta}*m_{X})(\bm{v}_{i})$ and subtracting the self contribution.
We use the Fourier convention $\widehat{G}_{\vartheta}(\bm{k}) = \int_{\mathbb{R}^{3}} G_{\vartheta}(\bm{u})e^{-\ii\bm{k}\cdot\bm{u}}\dd\bm{u}$.
Rotational symmetry reduces these transforms to one-dimensional radial integrals, evaluated by an $n_{q}$-point Gauss-Legendre rule and denoted as $\widehat{G}_{\vartheta}^{[n_{q}]}$.
The radial formulas and zero modes are given in \cref{app:fourier-kernels}.

We use a padded cubic mesh of side length $S$, even number of grids $n_{\mathrm{pad}}$, and spacing $h_{v}=S/n_{\mathrm{pad}}$.
The real, even assignment window gives weights $w_{i\bm{g}}=W_{h}(\bm{v}_{i}-\bm{v}_{\bm{g}})\ge0$ with $\sum_{\bm{g}}w_{i\bm{g}}=1$.
For stencil radius $a_{h}=\sup_{w_{i\bm{g}}\ne0}\|\bm{v}_{\bm{g}}-\bm{v}_{i}\|_{\infty}$, we choose $S>R_{1}+2L+2a_{h}$ to exclude periodic-image interactions between stencil nodes.

Deposition and interpolation use the same weights $(\mathcal{P}_{h}m_{X})_{\bm{g}} = \frac{1}{Nh_{v}^{3}}\sum_{j=1}^{N}w_{j\bm{g}}\bm{x}_{j}$, $(\mathcal{I}_{h}z)_{i} = \sum_{\bm{g}}w_{i\bm{g}}z_{\bm{g}}$, where $z$ is a grid field.
For mesh modes
\begin{equation}\label{eq:Kh}
	\mathcal{K}_{h} = \frac{2\pi}{S} \left\{ - \frac{n_{\mathrm{pad}}}{2},\ldots, \frac{n_{\mathrm{pad}}}{2}-1 \right\}^{3},
\end{equation}
with nonzero denominator, the assignment-compensated multiplier is
\begin{equation}\label{eq:diffusion-alias-influence}
	\widehat{\mathcal{G}}_{h}^{G}(\bm{k}) = \frac{ \sum_{\bm{m}\in\mathcal{A}} |\widehat{W}_{h}(\bm{k}_{\bm{m}})|^{2} \widehat{G}_{\vartheta}^{[n_{q}]}(\bm{k}_{\bm{m}})}{\left( \sum_{\bm{m}\in\mathcal{A}} |\widehat{W}_{h}(\bm{k}_{\bm{m}})|^{2} \right)^{2}},
	\qquad
	\bm{k}_{\bm{m}}=\bm{k}+\frac{2\pi}{h_{v}}\bm{m} ,
\end{equation}
where $\widehat{W}_{h}$ is the Fourier transform of the assignment window, and $\mathcal{A}\subset\mathbb{Z}^{3}$ is the retained alias set containing $\bm{0}$.
These multipliers are precomputed using the least-squares construction \cite{deserno1998meshI,deserno1998meshII}, with details presented the supplementary material.

With forward and inverse mesh transforms normalized by $h_{v}^{3}$ and $S^{-3}$, respectively, the long-range convolution is
\begin{equation}\label{eq:pppm-long-range-tensor-sum}
	\mathcal{E}_{h}^{G}[X]_{i} = \operatorname{Re}\left(
            \mathcal{I}_{h}\mathcal{F}_{h}^{-1}
            \left[
                \widehat{\mathcal{G}}_{h}^{G}
                \mathcal{F}_{h}\mathcal{P}_{h}m_{X}
            \right]
        \right)_{i} \approx\frac{1}{N}\sum_{j=1}^{N}G_\vartheta(\bm v_i-\bm v_j)\bm{x}_j  .
\end{equation}
The complete evaluator is
\begin{equation}\label{eq:complete-pppm-tensor-sum}
	\widetilde{\mathcal{S}}_{G}[X]_{i} = \frac{1}{N}\sum_{j\ne i, ~ u_{ij}\le u_{c}} G_{S}(\bm{u}_{ij})\bm{x}_{j} +\mathcal{E}_{h}^{G}[X]_{i} -\frac{1}{N}G_{\vartheta}(\bm{0})\bm{x}_{i},
\end{equation}
where self correction $\bm{U}_{\vartheta}(\bm{0})=2\mu\bm{I}/\sqrt{\pi}$ and $\bm{K}_{\vartheta}(\bm{0})=\bm{0}$.
The evaluation of advection, diffusion and covariance action are
\begin{equation}\label{eq:matrix-free-covariance-action}
	\begin{aligned}
		\widetilde{\bm{A}}_{i} = \widetilde{\mathcal{S}}_{\bm{K}}[1]_{i},
		\qquad
		\widetilde{\bm{D}}_{i} = \widetilde{\mathcal{S}}_{\bm{U}}[\bm{I}]_{i}, 
        \qquad
		(\widetilde{C}X)_{i} = \widetilde{\bm{D}}_{i}\bm{x}_{i} - \widetilde{\mathcal{S}}_{\bm{U}}[X]_{i}.
	\end{aligned}
\end{equation}

With average neighbor count $n_{c}$, assignment support $p_{\mathrm{asg}}^{3}$, and $N_{g}=n_{\mathrm{pad}}^{3}$ mesh points, each kernel-sum evaluation or covariance action costs $\mathcal{O}(Nn_{c}+Np_{\mathrm{asg}}^{3}+N_{g}\log N_{g})$.

\subsection{Error estimation and parameter selection}
\label{sec:error}

For $G\in\{\bm{K},\bm{U}\}$, define the total kernel error bound by
\begin{equation}\label{eq:total-kernel-error}
	\mathcal{E}_{G}^{\mathrm{tot}} = \mathcal{E}_{G}^{S} + \mathcal{E}_{G}^{F} + \mathcal{E}_{G}^{\mathrm{PM}} + \mathcal{E}_{G}^{Q} ,
\end{equation}
where the four terms account for short-range truncation, Fourier truncation, particle--mesh transfer, and radial quadrature, respectively.
For kernels and kernel-sum errors, we denote $\|\cdot\|$ as the Euclidean norm for vectors and the Frobenius norm for matrices.
For source blocks, define $\|X\|=N^{-1}\sum_{j=1}^{N}\|\bm{x}_j\|_2$, where $\|\cdot\|_2$ is the spectral norm for matrices, the Euclidean norm for vectors, and the absolute value for scalars.
At a fixed particle configuration, define the RMS error by
\begin{equation}\label{eq:kernel-sum-rms-error}
    E_G[X] = \left[ \frac{1}{N}\sum_{i=1}^{N} \left\| \widetilde{\mathcal{S}}_G[X]_i - \mathcal{S}_G[X]_i \right\|^2 \right]^{1/2} .
    % \qquad G\in\{\bm{K},\bm{U}\}.
\end{equation}
Thus $E_{\bm{K}}:=E_{\bm{K}}[1]$ and $E_{\bm{U}}[\bm{I}]$ measure the RMS errors in the drift and diffusion tensors, respectively.

\begin{proposition}[Ewald--PPPM evaluation error]
\label{prop:ewald-pppm-evaluation-error}
Consider distinct particle velocities satisfying the geometric conditions in \Cref{subsec:diffusion-evaluation,subsec:diffusion-pppm}.
For $G\in\{\bm{K},\bm{U}\}$, the four error components satisfy the following bounds.
\begin{enumerate}
	\item
	For short-range truncation with $s=\mu u_{c}\ge1$, and an absolute constant $C_{0}$,
	\begin{equation}\label{eq:short-error-UK}
		\mathcal{E}_{\bm{U}}^{S} \le C_{0}\mu e^{-s^{2}} ,
		\qquad
		\mathcal{E}_{\bm{K}}^{S} \le C_{0}\mu^{2}e^{-s^{2}} .
	\end{equation}

	\item
    For Fourier truncation on $\mathcal{K}_{h}$ defined in \eqref{eq:Kh}, with $\mathcal{K}_{\infty}=(2\pi/S)\mathbb{Z}^{3}$, 
	\begin{equation}\label{eq:Fourier-tail-rate}
		\mathcal{E}_{G}^{F} = \frac{1}{S^{3}} \sum_{\bm{k}\in\mathcal{K}_{\infty}\setminus\mathcal{K}_{h}} \|\widehat{G}_{\vartheta}(\bm{k})\|_{F} \le C_{G}e^{-c_{G}\sqrt{k_{c}}},
		\quad
		k_{c}=\frac{\pi}{h_{v}}.
	\end{equation}

	\item
    For particle-mesh transfer with $p$-th order assignment compensation, % multiplier
    \begin{equation}\label{eq:particle-mesh-transfer-error}
    	\mathcal{E}_{G}^{\mathrm{PM}}\le C_{\mathrm{PM},G}h_{v}^{p}.
    \end{equation}

	\item
    For radial Gauss--Legendre quadrature on $[0,R_{1}]$ with $n_{q}$ nodes,
    \begin{equation}\label{eq:radial-quadrature-error}
    	\mathcal{E}_{G}^{Q}\le C_{Q,G}(h_{v})\ell_{q}^{2n_{q}},
    \end{equation}
    where $\ell_{q}$ is the maximum panel width.
\end{enumerate}
For fixed parameter settings, $C_{G}$, %$c_{G}$,
and $C_{\mathrm{PM},G}$ are independent of $h_{v}$, and $C_{Q,G}(h_{v})$ is independent of $\ell_{q}$.
The resulting RMS error and the error of the covariance action satisfy
\begin{equation}\label{eq:covariance-operator-error}
	E_{G}[X] \le \|X\|\mathcal{E}_{G}^{\mathrm{tot}}, 
    \qquad
	\|\widetilde{C}-C\|_{2} \le 2\mathcal{E}_{\bm{U}}^{\mathrm{tot}}. 
\end{equation}
\end{proposition}

\begin{proof}
With $s=\mu u_{c}$, short-range kernels in \cref{eq:U-diff,eq:K-adv} are bounded by
\[
    \mathcal{E}_{\bm{U}}^{S} = \left[ 2\left(\frac{\erfc(s)}{u_{c}}\right)^{2} + \frac{4\mu^{2}}{\pi}e^{-2s^{2}} \right]^{1/2}, \qquad
    \mathcal{E}_{\bm{K}}^{S} = \frac{4\mu}{\sqrt{\pi}u_{c}}e^{-s^{2}} + \frac{2\erfc(s)}{u_{c}^{2}}.
\]
Using $\erfc(s)\le e^{-s^{2}}/(\sqrt{\pi}s)$ and $s\ge1$ proves \eqref{eq:short-error-UK}.

For the long-range contribution, define $\beta_{i}(\bm{k}) = \sum_{\bm{g}} w_{i\bm{g}} e^{\ii\bm{k}\cdot\bm{v}_{\bm{g}}}$ and the finite Fourier kernel and pair response by
\begin{equation}
	P_{h}^{G}(\bm{u}) = \operatorname{Re}\frac{1}{S^{3}} \sum_{\bm{k}\in\mathcal{K}_{h}} \widehat{G}_{\vartheta}(\bm{k}) e^{\ii\bm{k}\cdot\bm{u}}, 
    \quad
	B_{ij}^{G} = \operatorname{Re}\frac{1}{S^{3}} \sum_{\bm{k}\in\mathcal{K}_{h}} \beta_{i}(\bm{k})\overline{\beta_{j}(\bm{k})} \widehat{\mathcal{G}}_{h}^{G}(\bm{k}). 
\end{equation}
Let $B_{ij}^{G,\mathrm{ex}}$ use the exact-integral influence multiplier.
The pair error decomposes as
\[
		B_{ij}^{G}-G_{\vartheta}(\bm{u}_{ij}) = \left(B_{ij}^{G}-B_{ij}^{G,\mathrm{ex}}\right) + \left(B_{ij}^{G,\mathrm{ex}}-P_{h}^{G}(\bm{u}_{ij})\right) + \left(P_{h}^{G}(\bm{u}_{ij})-G_{\vartheta}(\bm{u}_{ij})\right).
\]
The three terms represent radial quadrature, particle--mesh transfer, and Fourier truncation, respectively, with bounds uniform over all particle pairs, including self responses.

For the third term, the no-image condition reduces the error to the Fourier tail in \eqref{eq:Fourier-tail-rate}, and the stretched-exponential bound follows from the Gevrey regularity established in \cref{app:fourier-kernels}.
For the second term, the $p$th-order consistency of the compensated particle--mesh transfer gives \eqref{eq:particle-mesh-transfer-error} uniformly over particle pairs.
For the first term, the $n_{q}$-point Gauss--Legendre rule gives a composite quadrature error of order $\ell_{q}^{2n_{q}}$ for the smooth radial integrands, proving \eqref{eq:radial-quadrature-error}.
The assignment, aliasing, and quadrature remainder estimates are detailed in the supplementary material.

Combining the four components yields
\[
	\left\| \widetilde{\mathcal{S}}_{G}[X]_{i} - \mathcal{S}_{G}[X]_{i} \right\|_{F} \le \frac{\mathcal{E}_{G}^{\mathrm{tot}}}{N} \sum_{j=1}^{N}\|\bm{x}_{j}\|_{2},
\]
and taking the RMS proves the first error bound in\eqref{eq:covariance-operator-error}.
For the covariance action, shared tensor evaluation cancels the self responses, leaving off-diagonal pair errors bounded by $\mathcal{E}_{\bm{U}}^{\mathrm{tot}}$.
The block row and column sums of spectral norms are therefore bounded by $2(N-1)\mathcal{E}_{\bm{U}}^{\mathrm{tot}}/N$, proving \eqref{eq:covariance-operator-error}.
\end{proof}

For fixed $N$, these error bounds provide the drift and covariance tolerances $\varepsilon_{A}$ and $\varepsilon_{C}$ in \cref{eq:cayley-coefficient-errors}, while the Lanczos sampling error $\varepsilon_{\mathrm{cov}}$ is analyzed separately.

\paragraph{Parameter selection}
Given a target kernel tolerance $\varepsilon$, allocate $\varepsilon_{S}+\varepsilon_{F}+\varepsilon_{\mathrm{PM}}+\varepsilon_{Q}\le\varepsilon$.
The short-range bounds are satisfied by
\begin{equation}\label{eq:short-range-parameter-choice}
	s = \max\left\{ 1, \sqrt{\log\left(1+\frac{C_{S}(\mu)}{\varepsilon_{S}}\right)} \right\},
	\qquad
	u_{c}=\frac{s}{\mu},
	\qquad
	C_{S}(\mu)=C_{0}(\mu+\mu^{2}).
\end{equation}
Thus $s=\mathcal{O}(\sqrt{\log(\varepsilon_{S}^{-1})})$ at fixed $\mu$.
Choose the Fourier cutoff to satisfy
\[
	k_{c} \ge \max_{G\in\{\bm{K},\bm{U}\}} c_{G}^{-2} \left[ \log\left(1+\frac{C_{G}}{\varepsilon_{F}}\right) \right]^{2},
\]
and select the assignment window, alias set, and radial quadrature parameters to meet the remaining error tolerances.

The split parameter $\mu$ balances short-range and FFT work subject to the error bounds.
For a fixed box, bounded $s$, and configurations with $n_{c}=\mathcal{O}(Nu_{c}^{3})$, choosing $\mu\asymp N^{1/3}$ gives $n_{c}=\mathcal{O}(1)$.
With $h_{v}\asymp\mu^{-1}$, the padded grid has $N_{g}=\mathcal{O}(N)$ points, yielding $\mathcal{O}(N\log N)$ work per kernel-sum evaluation for fixed assignment order.
The computational cost per time step remains $\mathcal{O}(N\log N)$ when the Lanczos rank remains bounded, and the prescribed evaluator and sampling tolerances are satisfied.

\section{Krylov Sampling and Conservative Cayley Integration}
\label{sec:conservative-cayley}

Using the matrix-free covariance actions from \Cref{sec:EwaldPPPM}, we combine Lanczos noise sampling with a conservative Cayley update without explicitly assembling $C$ or $C^{1/2}$.

\subsection{Matrix-free Lanczos sampling}
\label{subsec:matrix-free-lanczos}

At a fixed particle configuration, first consider the exact covariance $C = C^{T} \succeq 0$.
Draw $\bm{\xi}\sim\mathcal{N}(\bm{0},I_{3N})$ and initialize Lanczos with $\bm{b}=C\bm{\xi}$, keeping the sampled noise orthogonal to $\operatorname{Null}(C)$ and preserving the momentum and energy constraints.
Initialize $\bm{q}_{0}=\bm{0}$, $\beta_{0}=0$, and $\bm{q}_{1}=\bm{b}/\|\bm{b}\|_{2}$, and apply the matrix-free covariance action at each Lanczos iteration
\begin{equation}\label{eq:lanczos-recurrence}
	\begin{aligned}
		\bm{z}_{j} &= C\bm{q}_{j},
		\qquad
		\alpha_{j}=\bm{q}_{j}^{T}\bm{z}_{j}, \\
		\bm{w}_{j} &= \bm{z}_{j}-\alpha_{j}\bm{q}_{j} -\beta_{j-1}\bm{q}_{j-1},
		\qquad
		\beta_{j}=\|\bm{w}_{j}\|_{2}.
	\end{aligned}
\end{equation}
For $\beta_{j}>0$, set $\bm{q}_{j+1}=\bm{w}_{j}/\beta_{j}$. If $\beta_j=0$, the iteration terminates with an invariant Krylov subspace.

After $r$ iterations, $Q_{r}=[\bm{q}_{1},\ldots,\bm{q}_{r}]$ has orthonormal columns spanning $\mathcal{K}_{r}(C,\bm{b})=\operatorname{span}\{\bm{b},C\bm{b},\ldots,C^{r-1}\bm{b}\}$ and satisfies
\begin{equation}\label{eq:lanczos-range-start}
	CQ_{r} = Q_{r}T_{r}+\bm{w}_{r}\bm{e}_{r}^{T},
	\qquad
	T_{r}=Q_{r}^{T}CQ_{r},
\end{equation}
where $T_{r}$ is tri-diagonal symmetric with diagonal entries $\alpha_{1}, \ldots, \alpha_{r}$ and off-diagonal entries $\beta_{1}, \ldots, \beta_{r-1}$.
The range-start approximation of noise $C^{1/2}\bm{\xi}$ is:
\begin{equation}\label{eq:lanczos-sqrt-action}
	\bm{\eta}_{r} = \|\bm{b}\|_{2}Q_{r}f_{\tau}(T_{r})\bm{e}_{1},
	\qquad
	f_{\tau}(\lambda) =
	\begin{cases}
		\lambda^{-1/2}, & \lambda>\tau, \\
		0, & \lambda\le\tau,
	\end{cases}
\end{equation}
with Ritz threshold $\tau\ge0$.
This construction uses $C^{-1/2}(C\bm{\xi})=C^{1/2}\bm{\xi}$ on the positive spectral subspace, while maintaining $\bm{\eta}_{r} \in \operatorname{Range}(C)$.

Let $\bm{\eta}_{r}^{0}=\|\bm{b}\|_{2}Q_{r}T_{r}^{-1/2}\bm{e}_{1}$ denote the unthreshold sample.
If the positive spectrum of $C$ lies in $[a,\Lambda]$ with $a>0$, the polynomial approximation gives \cite{musco2018lanczos}
\begin{equation}\label{eq:lanczos-polynomial-error}
    \|\bm{\eta}_{r}-C^{1/2}\bm{\xi}\|_{2} \le{} 2\|\bm{b}\|_{2} \min_{p\in\mathcal{P}_{r-1}} \max_{\lambda\in[a,\Lambda]} |\lambda^{-1/2}-p(\lambda)| +\|\bm{\eta}_{r}-\bm{\eta}_{r}^{0}\|_{2},
\end{equation}
where $\mathcal{P}_{r-1}$ denotes polynomials of degree at most $r-1$, and the two terms bound the Krylov approximation error and the thresholding perturbation, respectively.

To reduce variations in local diffusion scales, introduce the block-diagonal preconditioner \cite{chow2014preconditioned}
\begin{equation}\label{eq:block-preconditioner}
	M=\operatorname{diag}(\bm{D}_{1},\ldots,\bm{D}_{N}),
	\qquad
	H=M^{-1/2}CM^{-1/2},
\end{equation}
with $\bm{D}_{i}\succ0$.
Applying the same range-start construction to $\bm{b}_{H}=H\bm{\xi}$ gives
\begin{equation}\label{eq:preconditioned-lanczos-noise}
	\bm{\eta}_{r}^{\mathrm{pc}} = M^{1/2}\|\bm{b}_{H}\|_{2} Q_{r}^{H}f_{\tau_{H}}(T_{r}^{H})\bm{e}_{1}.
\end{equation}
The corresponding exact sample $\bm{\eta}^{\mathrm{pc}}=M^{1/2}H^{1/2}\bm{\xi}$ has the required covariance
\begin{equation}\label{eq:preconditioned-covariance}
	\mathbb{E} \left[ \bm{\eta}^{\mathrm{pc}} (\bm{\eta}^{\mathrm{pc}})^{T} \mid V \right] = M^{1/2}HM^{1/2} = C.
\end{equation}
For the exact graph-Laplacian covariance, $0\preceq C\preceq2M$ implies $0\preceq H\preceq2I$.
Each action of $H$ requires one covariance action and two block-diagonal operations, retaining $\mathcal{O}(N \log N)$ cost per iteration.

\subsection{Conservative Cayley integration}
\label{subsec:conservative-cayley-step}

We advance the particles by the Cayley update
\begin{equation}\label{eq:cayley-transform}
	V^{n+1}=R_{K,n}V^{n},
	\qquad
    R_{K,n} = \left(I-\frac{1}{2}K_{n}\right)^{-1} \left(I+\frac{1}{2}K_{n}\right),
	\qquad
	K_{n}^{T}=-K_{n} .
\end{equation}
The midpoint form $V^{n+1}-V^{n}=K_{n}(V^{n+1}+V^{n})/2$ preserves kinetic energy, while $K_{n}T_{\alpha}=0$ ensures momentum conservation \cite{hairer2006geometric}.

At $t^{n}=nh$, denote $\widetilde{A}_{n}=\widetilde{A}(V^{n})$ and $\widetilde{C}_{n}=\widetilde{C}(V^{n})$, and let $\bm{\eta}_{r,n}$ be the preconditioned sample in \eqref{eq:preconditioned-lanczos-noise}.
To represent tangent increments by low-rank skew generators, we introduce an auxiliary direction $g_{n}$ satisfying $T_{\alpha}^{T}g_{n}=0$ and $d_{n}=(V^{n})^{T}g_{n}>0$.
For consistency with \eqref{eq:particle-sde}, define the corrected drift and stochastic increment by
\begin{equation}\label{eq:implemented-cayley-quantities}
	\widetilde{a}_{n}^{\star} = \widetilde{A}_{n} - \frac{\widetilde{C}_{n}g_{n} - (\operatorname{tr}\widetilde{C}_{n})g_{n}}{2d_{n}},
	\qquad
	q_{n} = \sqrt{h}\bm{\eta}_{r,n} + h\widetilde{a}_{n}^{\star}.
\end{equation}
The correction is justified by the conditional-moment expansion in the proof of \cref{prop:cayley-consistency-conservation}.

Anti-symmetrizing the rank-one map $q_{n}g_{n}^{T}/d_{n}$ gives
\begin{equation}\label{eq:cayley-main-update}
	K_{n} = \frac{q_{n}g_{n}^{T}-g_{n}q_{n}^{T}}{d_{n}},
	\qquad
	K_{n}V^{n} = q_{n} - \frac{g_{n}(V^{n})^{T}q_{n}}{d_{n}}.
\end{equation}
Thus $K_{n}V^{n}=q_{n}$ for tangent increments satisfying $(V^{n})^{T}q_{n}=0$, and $T_{\alpha}^{T}q_{n}=T_{\alpha}^{T}g_{n}=0$ give $K_{n}T_{\alpha}=0$.
The trace term in \eqref{eq:implemented-cayley-quantities} is parallel to $g_{n}$ and cancels from $K_{n}$, which needs not be evaluated.
We choose $g_{n}=-\widetilde{A}_{n}$, motivated by the exact Coulomb identity $-V^{T}A(V) = 2N^{-1} \sum_{i<j}u_{ij}^{-1} > 0$, with the required positive $d_{n}$.

Since $K_{n}$ has rank at most two, the Woodbury identity gives
\begin{equation}\label{eq:woodbury-cayley-action}
	V^{n+1} = V^{n} + 2[q_{n},g_{n}] \left( 2d_{n}I_{2} - [g_{n},-q_{n}]^{T}[q_{n},g_{n}] \right)^{-1} [g_{n},-q_{n}]^{T}V^{n}.
\end{equation}
Once $q_{n}$ and $g_{n}$ are available, the update requires one $2\times2$ solve and $\mathcal{O}(N)$ vector work.

\begin{proposition}[Conservation, consistency, and weak convergence]
\label{prop:cayley-consistency-conservation}
For fixed $N$, let $A$ and $C=C^{T}\succeq0$ have bounded smooth derivatives on a neighborhood of the compact momentum--energy manifold $\mathcal{M}$ and satisfy
\begin{equation}\label{eq:cayley-structural-identities}
	CT_{\alpha}=0,
	\qquad
	CV=0,
	\qquad
	T_{\alpha}^{T}A=0,
	\qquad
	V^{T}A=-\frac{1}{2}\operatorname{tr}C.
\end{equation}
For the evaluator and range-start sampler constructed above, assume that $g$ is uniformly bounded and $V^{T}g\ge d_{0}>0$.
Let $\bm{\eta}_{r}$ be conditionally symmetric with uniformly bounded conditional fourth moments, and define $\widetilde{C}_{r}=\mathbb{E}[\bm{\eta}_{r}\bm{\eta}_{r}^{T}\mid V]$.
Suppose uniformly on $\mathcal{M}$ that
\begin{equation}\label{eq:cayley-coefficient-errors}
	\|\widetilde{A}-A\|_{2}\le\varepsilon_{A},
	\qquad
	\|\widetilde{C}-C\|_{2}\le\varepsilon_{C},
	\qquad
	\|\widetilde{C}_{r}-\widetilde{C}\|_{2}
	\le\varepsilon_{\mathrm{cov}}.
\end{equation}
With $\varepsilon=\varepsilon_{A}+\varepsilon_{C}+\varepsilon_{\mathrm{cov}}$, the Cayley update satisfies:
\begin{enumerate}
	\item
	For every $h>0$, momentum and kinetic energy are preserved pathwise:
	\begin{equation}\label{eq:cayley-invariants}
		T_{\alpha}^{T}V^{n+1}=T_{\alpha}^{T}V^{n},
		\qquad
		\|V^{n+1}\|_{2}^{2}=\|V^{n}\|_{2}^{2}.
	\end{equation}

	\item
	For $\Delta V=V^{n+1}-V^{n}$ and sufficiently small $h$, the conditional moments satisfy
	\begin{equation}\label{eq:cayley-moment-error}
		\begin{aligned}
			\left\| \mathbb{E}[\Delta V\mid V^{n}] -hA(V^{n}) \right\|_{2} &\le c(h^{2}+h\varepsilon), \\
			\left\| \operatorname{Cov}[\Delta V\mid V^{n}] -hC(V^{n}) \right\|_{2} &\le c(h^{2}+h\varepsilon).
		\end{aligned}
	\end{equation}

	\item
	For every $\Phi\in C_{b}^{4}(\mathbb{R}^{3N})$, suppose the backward Kolmogorov solution has uniformly bounded $C_{b}^{1,4}$ derivatives up to time $T$.
	Then
	\begin{equation}\label{eq:perturbed-global-weak}
		\left| \mathbb{E}\Phi(V^{n}) - \mathbb{E}\Phi(V(t^{n})) \right| \le C_{\Phi,T}(h+\varepsilon),
		\qquad
		t^{n}=nh\le T,
	\end{equation}
	where $V(t)$ solves \eqref{eq:particle-sde} with the same initial state.
	The constants are independent of $h$ and the error tolerances within a fixed bounded range.
\end{enumerate}
\end{proposition}

\begin{proof}
Since $\widetilde{C}$ is symmetric and $\widetilde{C} T_{\alpha} = 0$, the range-started Lanczos construction yields $T_{\alpha}^{T}\bm{\eta}_{r}=0$.
The definitions of the drift and lift yield $T_{\alpha}^{T} q = T_{\alpha}^{T} g = 0$ and $K T_{\alpha} = 0$.
Therefore, we have $R_{K} T_{\alpha} = R_{K}^{T} T_{\alpha} = T_{\alpha}$ and momentum conservation $T_{\alpha}^{T} V^{n+1} = T_{\alpha}^{T} V^{n}$.
Additionally, $K^{T}=-K$, and $R_{K}$ is orthogonal, proving kinetic energy conservation in \cref{eq:cayley-invariants}.

Condition on $V=V^{n}$ and set $d=V^{T}g$ and $\Pi_{g}=I-gV^{T}/d$.
The Cayley update gives $\Delta V = \left(I-\frac{1}{2}K\right)^{-1}KV$ and $KV=\Pi_{g}q$.
Conditional symmetry gives $\mathbb{E}[q\mid V]=h\widetilde{a}^{\star}$ and $\mathbb{E}[qq^{T}\mid V]=h\widetilde{C}_{r}+\mathcal{O}(h^{2})$.
Expanding the Cayley transform through cubic order, the leading odd noise terms vanish, and the fourth-moment bound controls the remainder using $\|(I-K/2)^{-1}\|_{2}\le1$.
Hence
\begin{equation}\label{eq:cayley-moment-expansion}
	\begin{aligned}
		\mathbb{E}[\Delta V\mid V] &= h\Pi_{g}\widetilde{a}^{\star} + \frac{h}{2d} \left[ \widetilde{C}_{r}\Pi_{g}^{T}g - g\operatorname{tr}(\Pi_{g}\widetilde{C}_{r}) \right] + \mathcal{O}(h^{2}), \\
		\operatorname{Cov}[\Delta V\mid V] &= h\Pi_{g}\widetilde{C}_{r}\Pi_{g}^{T} + \mathcal{O}(h^{2}).
	\end{aligned}
\end{equation}

For the exact coefficients, define $a^{\star}=A-[Cg-(\operatorname{tr}C)g]/(2d)$ using the same lift.
The structural identities give $V^{T}a^{\star}=V^{T}A+\frac{1}{2}\operatorname{tr}C=0$ and $\Pi_{g}C=C=C\Pi_{g}^{T}$.
The leading terms in \eqref{eq:cayley-moment-expansion} therefore reduce to
\[
	a^{\star} + \frac{Cg-(\operatorname{tr}C)g}{2d} = A,
	\qquad
	\Pi_{g}C\Pi_{g}^{T}=C,
\]
which explains the consistency of drift correction.
These leading expressions depend linearly on $\tilde{A}$, $\tilde{C}$ and $\tilde{C}_{r}$ with uniformly bounded factors, so that \eqref{eq:cayley-coefficient-errors} introduces an $\mathcal{O}(h\varepsilon)$ perturbation and proves \eqref{eq:cayley-moment-error}.

Conditional symmetry and the fourth-moment bound also give $\mathbb{E}[(\Delta V)^{\otimes3}\mid V]=\mathcal{O}(h^{2})$ and $\mathbb{E}[\|\Delta V\|_{2}^{4}\mid V]=\mathcal{O}(h^{2})$.
Taylor expansion then yields
\begin{equation}\label{eq:implemented-local-weak-error}
	\left| \mathbb{E}[\Phi(V^{n+1})\mid V^{n}] - \Phi(V^{n}) - h\mathcal{L}\Phi(V^{n}) \right| \le c_{\Phi}(h^{2}+h\varepsilon),
\end{equation}
where $\mathcal{L}\Phi=A\cdot\nabla\Phi+\frac{1}{2}C:\nabla^{2}\Phi$.
Applying this estimate to the backward Kolmogorov solution and summing over time steps with Gr\"onwall inequality proves \eqref{eq:perturbed-global-weak} \cite{kloeden1992numerical}.
Consequently, $\varepsilon_{A},\varepsilon_{C},\varepsilon_{\mathrm{cov}}=\mathcal{O}(h)$ retain first-order weak accuracy.
\end{proof}

With $r$ Lanczos iterations, range starting and the drift correction require at most $r+2$ covariance actions.
The total computational cost per step is
\begin{equation}\label{eq:cayley-cost-revised}
    T_{\mathrm{step}} = \mathcal{O} \left( (r+2) \left[ Nn_{c}+Np_{\mathrm{asg}}^{3}+N_{g}\log N_{g} \right] + Nr^{2}+r^{3}+N \right) .
\end{equation}
For bounded $r$, $n_{c}$, and $p_{\mathrm{asg}}$, with $N_{g}=\mathcal{O}(N)$ at the prescribed evaluator and sampling accuracy, the complete step costs $\mathcal{O}(N\log N)$.
\Cref{alg:ewald-krylov-cayley} summarizes the evolution, with Fourier multipliers precomputed for fixed evaluator parameters and particle-dependent quantities updated at each step.

\begin{algorithm}[H]
\caption{Fast conservative stochastic particle (FCSP) method}
\label{alg:ewald-krylov-cayley}
\begin{algorithmic}[1]
    \State Choose spatial parameters, time step $h$, sampling tolerance, and initial state $V^{0}$.
    \State Precompute the Fourier influence multipliers.
    \For{$n=0, \ldots, N_{t}-1$}
        \State Update neighbors and evaluate $\widetilde{A}_{n}$ and $\widetilde{\bm{D}}_{i,n}$.
		\State Define the matrix-free action of $\widetilde{C}_{n}$ through \cref{eq:matrix-free-covariance-action}.
		\State Choose $g_{n}$ and compute $d_{n}=(V^{n})^{T} g_{n}$.
		\State Generate $\eta_{r,n}$ by preconditioned range-start Lanczos in \cref{eq:preconditioned-lanczos-noise}.
		\State Form $q_{n}$ using \eqref{eq:implemented-cayley-quantities}.
		\State Compute $V^{n+1}$ using Cayley update \eqref{eq:woodbury-cayley-action}.
    \EndFor
\State \textbf{return} $\{V^{n}\}_{n=0}^{N_{t}}$.
\end{algorithmic}
\end{algorithm}

\section{Numerical Experiments}
\label{sec:numerical}
\suppressfloats[t]

We assess the accuracy and convergence of the present FCSP method against Landau references for anisotropic Gaussian, product-bimodal, and isotropic radial initial distributions, comparing the directional energy exchange and distribution evolution.
We then examine computational cost and compare transient dynamics with fixed-group and random-pairing methods.

\subsection{Setup}
\label{subsec:paper-numerical-setup}

The Ewald--PPPM evaluator uses cubic B-spline assignment with $\mu=1.1c_{\mu}(N/1000)^{1/3}$, target mesh spacing $h_{v}=0.495/\mu$, and $s=3.5$.
We take $c_{\mu}=1$ to balance short-range and FFT work, except in the rare-beam and two-beam tests in \Cref{subsec:paper-fixed-groups,subsec:paper-random-pairing}, where $c_{\mu}=2$.

Each test uses $R$ independent runs with separately sampled initial configurations and Wiener paths.
The Landau references in \Cref{subsec:num-anisotropic,subsec:num-bimodal,subsec:num-rosenbluth} use conservative centered finite differences in velocity space and second-order Runge--Kutta time integration.
For run $\ell$, we evaluate $F_{\varphi,h}^{(\ell)}(t)=F_{\varphi}(V_{h}^{(\ell)}(t))$ using \eqref{eq:additive-observable} and compare it with $F_{\varphi,\mathrm{L}}(t)=\int_{\mathbb{R}^{3}}\varphi(\bm{v})f_{\mathrm{L}}(t,\bm{v})\dd\bm{v}$, where $f_{\mathrm{L}}$ is the Landau reference solution.
For a scalar statistic $Y$, define the run mean and signed relative error by
\begin{equation}\label{eq:num-relative-error}
	\overline{Y}_{h}(t)=\frac{1}{R}\sum_{\ell=1}^{R}Y_{h}^{(\ell)}(t), \qquad \operatorname{err}_{Y,h}(t)=\frac{\overline{Y}_{h}(t)-Y_{\mathrm{L}}(t)}{|Y_{\mathrm{L}}(t)|}, \qquad Y_{\mathrm{L}}(t)\ne0.
\end{equation}
Throughout the numerical experiments, the shaded bands indicate the pointwise $95\%$ Student-$t$ confidence intervals for the run means.

\subsection{Anisotropic relaxation}
\label{subsec:num-anisotropic}
We first examine directional energy exchange from the anisotropic Gaussian distribution $f_{0}^{\mathrm{A}}(\bm{v})=\mathcal{N}(\bm{v};\bm{0},\operatorname{diag}(4,4,1))$, with equilibrium temperature $T_{\mathrm{eq}} = 3$.
We track $T_{\perp}=(T_{x}+T_{y})/2$ and $T_{\parallel}=T_{z}$, where the directional temperatures are centered second moments.
We use $N = 64000$, $h = 0.02$, and $R = 8$ over $t \in [0,120]$, and the Landau reference uses $256^{3}$ cells on $[-13.75,13.75]^{3}$ with time step $0.002$.

For the entropy diagnostic \cite{carrillo2020particle,du2025structure}, we deposit the particle masses onto the $80^{3}$ mesh on $[-10,10]^{3}$ and smooth the resulting density by normalized Gaussian convolutions with standard deviation $\delta = 0.4$ and truncation at $4\delta$.
On the resulting density $\rho(t,\bm{k})$ at grid index $\bm{k}$, we compute $S_{h}(t)=\Delta v^{3} \sum_{\bm{k}} \rho(t,\bm{k}) \log \rho(t,\bm{k})$ for different methods and the Landau reference.

\begin{figure}[!htbp]
    \centering
    \includegraphics[width=0.8\linewidth]{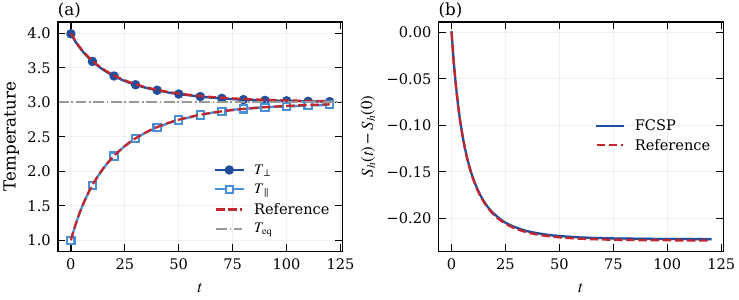}
    \caption{Anisotropic relaxation of (a) directional temperatures and (b) smoothed entropy for the anisotropic Gaussian distribution with $N=64000$, $h=0.02$, and $R=8$.}
     \label{fig:sisc-evolution}
\end{figure}

\Cref{fig:sisc-evolution} shows close agreement of the temperature evolution and smoothed entropy between our particle method and the Landau reference, with the relative error of temperature within $0.4\%$ at the recorded times.

\subsection{Product-bimodal relaxation}
\label{subsec:num-bimodal}

\begin{figure}[!htbp]
    \centering
    \includegraphics[width=0.9\linewidth]{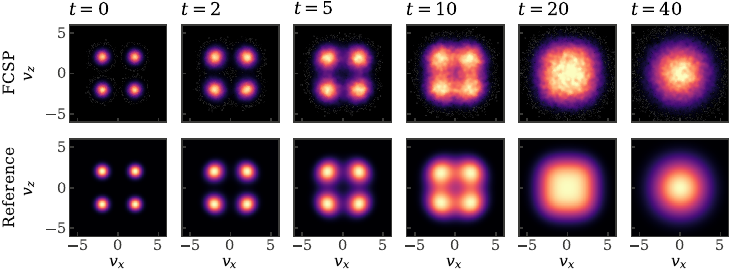}
    \caption{Comparison of product-bimodal relaxation between our particle method (top) and the Landau reference (bottom) on the $(v_{x},v_{z})$ plane.}
     \label{fig:num-bimodal-dist}
\end{figure}

To examine relaxation beyond second moments, we consider the product-bimodal initial distribution
\begin{equation}\label{eq:num-bimodal-law}
	f_{0}^{\mathrm{B}}(\bm{v}) =\prod_{\alpha=1}^{3}
	\left[
		\frac{1}{2}\mathcal{N}(v_{\alpha};2,0.25)
		+\frac{1}{2}\mathcal{N}(v_{\alpha};-2,0.25)
	\right] ,
\end{equation}
with equal directional temperatures $T_{\rm eq}=4.25$.
We use $8$ independent runs with $N = 64000$ and $h = 0.02$, and a reference computed on $256^{3}$ cells in $[-10,10]^{3}$ using time step $0.002$.
\Cref{fig:num-bimodal-dist} shows that our particle method closely reproduces the reference marginal evolutions on the $(v_{x},v_{z})$ plane as the four peaks merge into an approximately square profile and subsequently relax to the Maxwellian distribution.

To quantify local relaxation process, define $W_{\bm{c}}(\bm{v})=\exp(-\|(v_{x},v_{z})^{T}-\bm{c}\|_{2}^{2}/(2w^{2}))$ with $w=0.5$.
The peak average $\bar{W}_{\mathrm{peak}}=\frac{1}{4}\sum_{\bm{c}\in\{\pm2\}^{2}}W_{\bm{c}}$ and the center window $W_{(0,0)}$ measure peak depletion and center filling.

\begin{figure}[!htbp]
    \centering
    \includegraphics[width=0.95\linewidth]{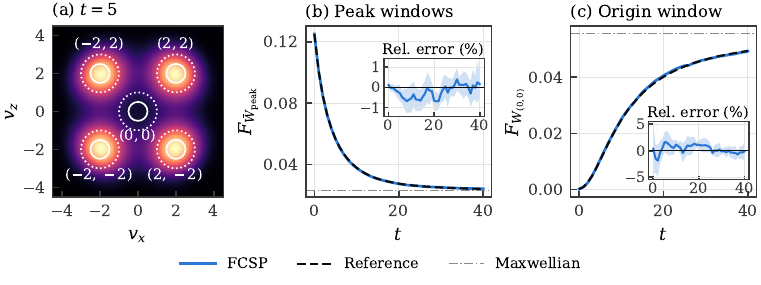}
    \caption{Comparison of window observables $F_{\bar W_{\rm peak}}$ (b) and $F_{W_{(0,0)}}$ (c), and the relative errors in subplots, between our particle method and the Landau reference for the product-bimodal distribution.
    Schematic diagram of local windows $\bar W_{\rm peak}$ and $W_{(0,0)}$ (a) on the reference marginal at $t=5$.}
      \label{fig:num-bimodal-windows}
\end{figure}

In \cref{fig:num-bimodal-windows}, the maximum absolute errors of the run means from the Landau reference are $2.9\times10^{-4}$ and $5.0\times10^{-4}$ for the peak average and the origin window, respectively.
These observables show that our method resolves depletion at initial peaks and accumulation at the center, complementing the marginal snapshots.

\begin{figure}[!htbp]
    \centering
    \includegraphics[width=0.4\linewidth]{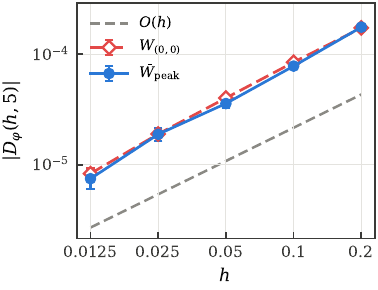}
    \caption{Weak time-step convergence $|D_{\varphi}(h,5)|$ of $\varphi=\bar W_{\rm peak}$ and $W_{(0,0)}$ for product-bimodal distribution with $N=64000$ and $R=64$ at $t=5$.}
    \label{fig:sisc-weak}
\end{figure}

\paragraph{Time-step convergence}
We assess temporal accuracy at $N=64000$ using $h\in\{0.2,0.1,0.05,0.025,0.0125\}$ and reference step $h_{\mathrm{ref}}=0.003125$.
Within each of $R=64$ paired runs, trajectories share the initial state, and coarser Wiener increments are sums of the finest increments.
Define the paired estimator
\begin{equation}\label{eq:num-paired-weak}
	D_{\varphi}(h,t) = \frac{1}{R}\sum_{\ell=1}^{R} \left[ F_{\varphi,h}^{(\ell)}(t) - F_{\varphi,h_{\mathrm{ref}}}^{(\ell)}(t) \right].
\end{equation}
At $t=5$, the fitted slopes in \cref{fig:sisc-weak} are $1.12$ and $1.09$ for $\varphi = \bar{W}_{\mathrm{peak}}$ and $\varphi=W_{(0,0)}$, respectively.
These results are consistent with first-order weak temporal convergence for observables measuring peak depletion and center filling.

\paragraph{Particle-number convergence}
We examine particle-number convergence of the peak-window and center-window observables and the $(v_{x},v_{z})$ marginal at $t=5$, with $h=0.02$ and $N$ ranging from $4000$ to $128000$.
For each $N$, we compute the relative root-mean-square error (RMSE) over $R=16$ independent runs
\begin{equation}\label{eq:num-rmse}
	\operatorname{RMSE}_{Y}(N) = \frac{1}{\|Y_{\mathrm{L}}\|}\left[\frac{1}{R}\sum_{\ell=1}^{R}\|Y^{(\ell)} - Y_{\mathrm{L}}\|^{2}\right]^{1/2},
	\qquad
	\|Y_{\mathrm{L}}\| > 0.
\end{equation}
For the window statistics, $Y^{(\ell)}=F_{\varphi,h}^{(\ell)}(5)$ and $Y_{\mathrm{L}}=F_{\varphi,\mathrm{L}}(5)$ for $\varphi\in\{\bar{W}_{\mathrm{peak}},W_{(0,0)}\}$.
For the distribution statistic, $Y^{(\ell)}$ and $Y_{\mathrm{L}}$ are the particle and reference marginals smoothed with the same normalized Gaussian kernel of covariance $\delta^{2}I_{2}$, with $\delta=0.1$.

\begin{figure}[!htbp]
    \centering
    \includegraphics[width=0.75\linewidth]{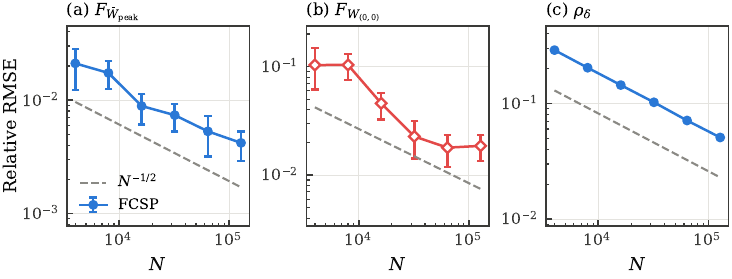}
    \caption{Relative RMSE for (a) $F_{\bar{W}_{\mathrm{peak}}}$, (b) $F_{W_{(0,0)}}$, and (c) the smoothed marginal at $t = 5$, with $h = 0.02$ and $R = 16$.}
    \label{fig:num-bimodal-particle}
\end{figure}

\Cref{fig:num-bimodal-particle} shows fitted slopes of $-0.49$, $-0.60$, and $-0.50$ for the peak window, center window, and smoothed marginal, respectively, consistent with particle number convergence $N^{-1/2}$ for local observables and smoothed distributions.
The marginal error slope remains between $-0.51$ and $-0.50$ for smoothing widths $\delta \in [0.1,0.5]$.

\subsection{Rosenbluth problem}
\label{subsec:num-rosenbluth}

\begin{figure}[!htbp]
    \centering
    \includegraphics[width=0.75\linewidth]{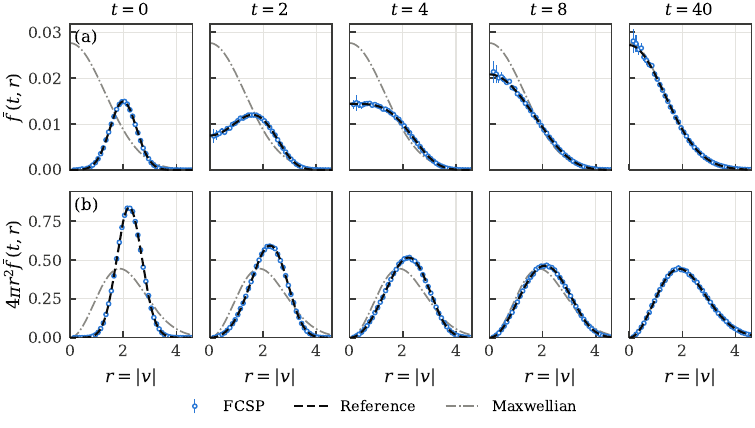}
    \caption{Comparison of radial relaxation between our particle method and the Landau reference.
	(a) Spherical average $\bar{f}(t,r)=(4\pi)^{-1}\int_{S^{2}}f(t,r\bm{\omega})\dd\bm{\omega}$.
	(b) Speed density $4\pi r^{2}\bar{f}(t,r)$, where $r=|\bm{v}|$.}
    \label{fig:rosenbluth-radial}
\end{figure}

We consider a Rosenbluth-type radial relaxation problem \cite{carrillo2020particle}, with an isotropic radial initial distribution
\begin{equation}\label{eq:num-rosenbluth}
	f_{0}^{\mathrm{R}}(\bm{v}) = Z^{-1}\exp\left( -\frac{(|\bm{v}|-r_{0})^{2}}{2\sigma_{\mathrm{sh}}^{2}}
	\right),
	\qquad
	r_{0}=2,
	\qquad
	\sigma_{\mathrm{sh}}=0.5,
\end{equation}
where $Z$ is the normalization.
We perform $R=8$ independent runs with $N=64000$ particles and time step $h=0.02$ over $t\in[0,40]$, and the Landau reference uses $256^{3}$ cells on $[-10,10]^{3}$ with time step $0.002$.
\Cref{fig:rosenbluth-radial} shows that our method captures center filling and shell broadening during relaxation toward the Maxwellian.

\begin{figure}[!htbp]
    \centering
    \includegraphics[width=0.6\linewidth]{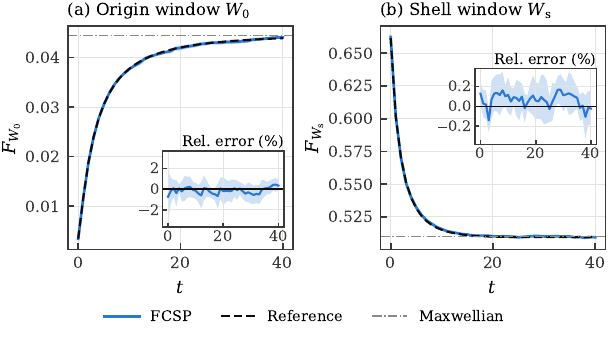}
    \caption{Comparison of window observables $F_{W_{0}}$ (a) and $F_{W_{\mathrm{s}}}$ (b), and relative errors in subplots, for the radial distribution.}
    \label{fig:rosenbluth-windows}
\end{figure}

We track the center and shell evolution using $W_{0}(\bm{v})=\exp(-|\bm{v}|^{2}/(2w^{2}))$ and $W_{\mathrm{s}}(\bm{v})=\exp(-(|\bm{v}|^{2}-r_{0}^{2})^{2}/(8r_{0}^{2}w^{2}))$, with $w=0.5$.
In \cref{fig:rosenbluth-windows}, the run-mean relative errors of $F_{W_{0}}$ and $F_{W_{\mathrm{s}}}$ remain below $0.75\%$ and $0.17\%$ in magnitude throughout the simulation, demonstrating accurate non-equilibrium radial relaxation.

\FloatBarrier

\begin{figure}[!htb]
    \centering
    \includegraphics[width=0.8\linewidth]{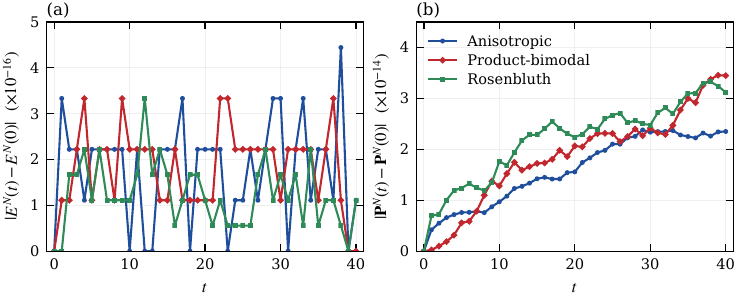}
    \caption{Conservation of kinetic energy (a) and momentum (b) for the anisotropic Gaussian, product-bimodal, and Rosenbluth initial distributions with $N=64000$ and $h=0.02$.}
    \label{fig:sisc-conservation}
\end{figure}

\paragraph{Conservation of momentum and energy}
The Cayley update preserves momentum and kinetic energy pathwise in the fully discrete particle system.
For all three initial distributions, \cref{fig:sisc-conservation} shows that the conservation errors remain at machine precision throughout the simulations.

\FloatBarrier

\subsection{Computational cost}
\label{subsec:paper-runtime-scaling}

\paragraph{Effect of block-diagonal preconditioning}
We compare the two Lanczos samplers with and without preconditioning at $N=64000$ for five distributions, with the target relative sample error of $10^{-6}$.
For each seed, both samplers use the same particle configuration and Gaussian draw, while each reference $\bm{\eta}_{\star}$ is obtained by extending the corresponding Lanczos iteration to rank $512$.
We measure the relative sample error by $\max_{J\in\mathcal{J}}\|(\bm{\eta}-\bm{\eta}_{\star})_{J}\|_{2}/\|(\bm{\eta}_{\star})_{J}\|_{2}$, where $\mathcal{J}$ contains the full particle set, the fastest $3\%$ of particles, and each sampled Gaussian component in the mixture cases.
Let $\mathcal{M}_{\bm{u},T}$ denote the density of $\mathcal{N}(\bm{u},T\bm{I}_{3})$, with $u=\sqrt{3(1-0.09)}$ and $a=3/64$.

\begin{table}[H]
    \centering
    \caption{Comparison of one-step Lanczos performance (unpreconditioned $\to$ preconditioned) for $N=64000$ on an NVIDIA Tesla V100S-PCIE-32GB GPU.
    Ranks, step times, and relative error are medians over nine seeds with speedups.}
    \label{tab:preconditioned-lanczos}
    \small
    \setlength{\tabcolsep}{4pt}
    \begin{tabular}{@{}lcccc@{}}
        \hline
        Initial density & Rank & Step time (s) & Speedup & Relative error\\
        \hline
        $\mathcal M_{\bm0,1}$ & 31$\to$5 & 3.15$\to$0.88 & 3.6 & 9.1e-7$\to$3.7e-7\\[2pt]
        $\mathcal N(\bm0,\operatorname{diag}(4,4,1))$ & 47$\to$5 & 10.42$\to$1.78 & 5.9 & 8.9e-7$\to$8.1e-7\\[2pt]
        $\frac12\mathcal M_{u\bm e_1,0.09}+\frac12\mathcal M_{-u\bm e_1,0.09}$ & 28$\to$7 & 7.64$\to$3.17 & 2.4 & 8.9e-7$\to$8.3e-7\\[2pt]
        $\frac{124}{125}\mathcal M_{-a\bm e_1,0.25}+\frac1{125}\mathcal M_{124a\bm e_1,0.25}$ & 100$\to$7 & 14.57$\to$2.12 & 6.9 & 9.3e-7$\to$1.8e-7\\[2pt]
        $\frac{124}{125}\mathcal M_{\bm0,1}+\frac1{125}\mathcal M_{\bm0,32}$ & 234$\to$5 & 71.57$\to$2.63 & 27.2 & 9.8e-7$\to$3.7e-7\\[2pt]
        \hline
    \end{tabular}
\end{table}

At the prescribed sample accuracy, preconditioning reduces the median Lanczos ranks to $5$--$7$ and accelerates the step time by factors of $2.4$--$27.2$ in \cref{tab:preconditioned-lanczos}.
The largest speedups occur for the two-temperature and rare fast-beam mixtures, consistent with the role of block normalization in reducing disparities in local diffusion scales.

\paragraph{Scaling with particle number}
For the anisotropic test in \Cref{subsec:num-anisotropic}, we compare our method with the full-interaction modified midpoint method \cite{fu2025energy} at $h = 0.02$ on an NVIDIA A100-SXM4-80GB GPU, reporting median step times without initial setup.
We use $c_{\mu}=1$, Lanczos rank $4$, and target mesh spacing $h_{v}=0.619/\mu$ for $N\ge1000$, $0.309/\mu$ for $N=100$, and $0.413/\mu$ for $N=200,500$.
For particle numbers ranging from $100$ to $16000$, $32$ runs with same initial configurations yield comparable relative errors in the mean $T_{\parallel}$ at $t=10$ within statistical uncertainty.

\begin{figure}[!htbp]
    \centering
    \includegraphics[width=0.45\linewidth]{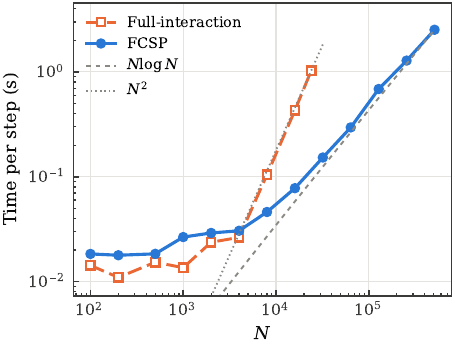}
    \caption{Comparison of simulation time per step for anisotropic relaxation between our method and the full-interaction method by Fu et al. with $N$ varying from $100$ to $512000$.}
    \label{fig:sisc-scaling}
\end{figure}

In \cref{fig:sisc-scaling}, step times scale as $N^{1.02}$ for our method and $N^{2.04}$ for the full-interaction scheme, consistent with fixed-rank $\mathcal{O}(N\log N)$ and direct-pair $\mathcal{O}(N^{2})$ costs, respectively.
Our method advances $N=512000$ particles in $2.5$ seconds per step, while the dense pair-array implementation exceeds GPU memory at $N=32000$, demonstrating the scalability of matrix-free evaluation for large fully coupled systems.

\subsection{Comparison with fixed groups}
\label{subsec:paper-fixed-groups}

We examine the effect of fixed-group isolation by comparing our fully coupled method with a grouped implementation of the modified midpoint method of Fu et al. \cite{fu2025energy}, with $N=10000$, $h=0.02$, and the same initial configurations.
The grouped scheme evolves disjoint groups of size $n$ with pair weight $1/(n-1)$, conserving momentum and energy within each group.
For the anisotropic initial distribution in \Cref{subsec:num-anisotropic}, we use $R=32$ independent runs and $n=10$, $40$, and $100$ over $t\in[0,40]$.

\begin{figure}[!htbp]
    \centering
    \includegraphics[width=0.75\linewidth]{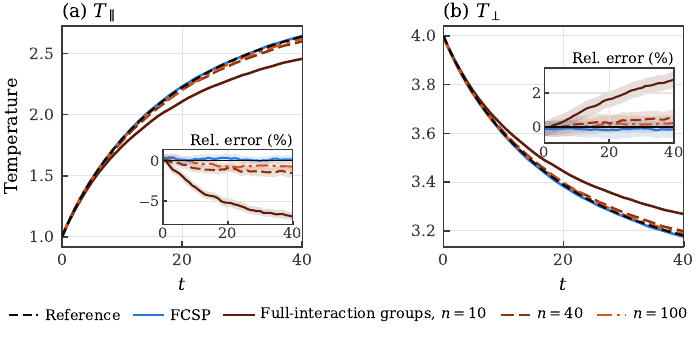}
    \caption{Comparison of anisotropic relaxation of $T_\parallel$ and $T_\perp$ with relative errors in subplots, in \Cref{subsec:num-anisotropic} between our fully coupled method against the grouped implementation of Fu et al. \cite{fu2025energy}, with fixed groups of size $n=10$, $40$, or $100$, and the Landau reference.}
    \label{fig:num-groups-benchmark}
\end{figure}

In \cref{fig:num-groups-benchmark}, the fixed group method underestimates $T_{\parallel}$ at $t=40$ by $6.91\%$, $1.50\%$, and $0.74\%$, respectively, compared with the relative error of $(0.17\pm0.43)\%$ for our method.
The decreasing discrepancy with group size is consistent with the influence of additional group-wise conservation constraints that suppress momentum and energy exchange between groups.

To expose the effect of restricted energy exchange more clearly, we consider a rare fast beam interacting with a cold core:
\begin{equation}\label{eq:num-rare-beam}
    f_{0}(\bm{v}) = (1-p)\mathcal{N}\left( \bm{v};-6p\bm{e}_{1},\frac{1}{4}I_{3} \right) + p\mathcal{N}\left( \bm{v};6(1-p)\bm{e}_{1},\frac{1}{4}I_{3} \right),
    \quad
    p=\frac{1}{125}.
\end{equation}

Each initial configuration contains $N_{b}=pN=80$ beam particles and $N_{c}=9920$ core particles, denoted as $b$ and $c$, with the beam carrying about $28\%$ of the initial kinetic energy.
We use $32$ independent runs over $t\in[0,200]$, shuffling the particles once before forming fixed groups of size $n\in\{40,100,250\}$.
We track the beam energy $E_{b}=(2N_{b})^{-1}\sum_{i\in b}|\bm{v}_{i}|^{2}$ and longitudinal velocity $u_{b}=N_{b}^{-1}\sum_{i\in b}\bm{v}_{i}\cdot\bm{e}_{1}$.
Core heating is measured by $\Delta T_{\mathrm{core}}(t)=T_{\mathrm{core}}(t)-T_{\mathrm{core}}(0)$, where $T_{\mathrm{core}}=(3N_{c})^{-1}\sum_{i\in c}|\bm{v}_{i}-\bar{\bm{v}}_{\mathrm{core}}|^{2}$ and $\bar{\bm{v}}_{\mathrm{core}}=N_{c}^{-1}\sum_{i\in c}\bm{v}_{i}$.

The population-resolved Landau reference evolves both component densities using common coefficients $\bm{A}[f]$ and $\bm{D}[f]$ evaluated from the total density $f = f_{\mathrm{beam}} + f_{\mathrm{core}}$.
It uses $256^{3}$ cells on $[-10,10]^{3}$ and time step $0.002$, with population statistics normalized by component masses.

\begin{figure}[!htbp]
    \centering
    \includegraphics[width=0.9\linewidth]{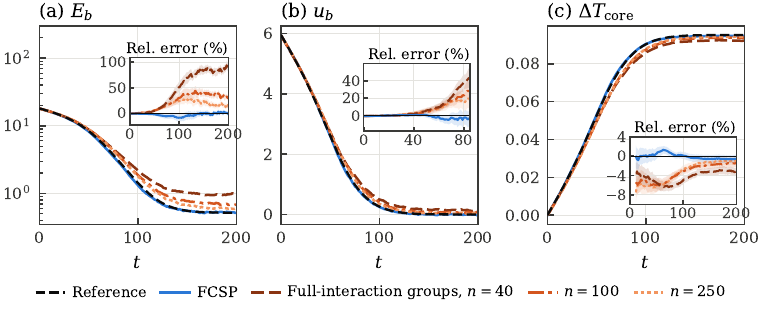}
    \caption{Comparison of rare-beam relaxation of the beam energy $E_{b}$ (a), beam velocity $u_{b}$ (b), and core heating $\Delta T_{\mathrm{core}}$ (c) with relative errors in subplots, between our fully coupled method and fixed-group isolation by Fu et al. and the Landau reference.}
    \label{fig:num-rare-beam}
\end{figure}

\Cref{fig:num-rare-beam} shows that fixed groups retain excess beam energy and delay beam slowing and core heating, with larger discrepancies for smaller groups.
Even for $n=250$, the relative error in the run-mean beam energy, averaged over $t\in[150,200]$, is $(17.3\pm3.3)\%$, compared with $(0.5\pm2.7)\%$ for our method.
Both schemes conserve total energy to round-off, while full coupling permits energy exchange across the entire system and resolves the redistribution between beam and core more accurately.

\subsection{Comparison with random pairing}
\label{subsec:paper-random-pairing}

We compare transient accuracy with the spherical-Brownian method (SBM) of Du et al. \cite{du2025structure}, which samples pairwise diffusion exactly and redraws the pairs at each step.
The initial distribution consists of two beams:
\begin{equation}\label{eq:num-beam-law}
	f_{0}(\bm{v}) = \frac{1}{2}\mathcal{N}(\bm{v};\bm{e}_{1},0.25I_{3}) + \frac{1}{2}\mathcal{N}(\bm{v};-\bm{e}_{1},0.25I_{3}).
\end{equation}

Both methods use the same $R = 8$ initial configurations of $N = 64000$ particles over $t \in [0,6]$.
We run the authors' \href{https://github.com/fishwithsheep/SBM}{public SBM code} with $h \in \{0.2,0.1,0.04\}$ and our method with $h = 0.2$, using a conservative Landau reference with second-order centered differences on $256^{3}$ cells in $[-10,10]^{3}$ and second-order Runge--Kutta integration with step $0.002$.

Define the Gaussian window $W_{x}(\bm{v})=\exp\left(- v_{x}^{2} / 2a^{2} \right)$ with $a=0.25$.
The observables $F_{W_{x}}$, $F_{v_{x}^{4}}$, and $F_{v_{y}^{2}}$ measure filling between the beams, the longitudinal fourth moment, and transverse kinetic energy, respectively.

\begin{figure}[!htbp]
    \centering
    \includegraphics[width=0.9\linewidth]{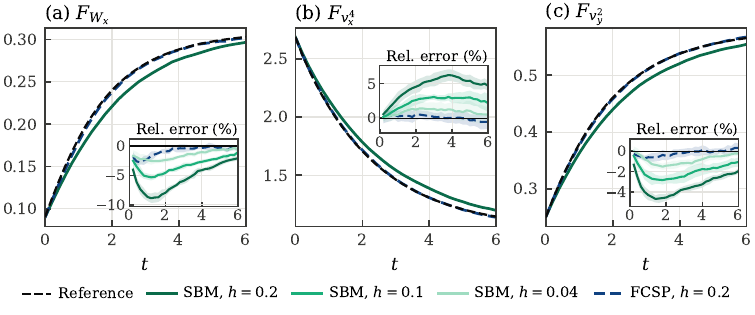}
    \caption{Comparison of $F_{W_{x}}$ (a), $F_{v_{x}^{4}}$ (b), and $F_{v_{y}^{2}}$ (c) with relative errors in subplots for two-beam relaxation between our method, SBM with different time steps and the Landau reference.}
    \label{fig:num-sbm-beams}
\end{figure}

The relaxation lag of SBM decreases under time-step refinement in \cref{fig:num-sbm-beams}.
At $t=1$, the relative error in $F_{W_{x}}$ is $-8.7\%$ for SBM and $-2.2\%$ for our method at $h=0.2$, while SBM reaches $-2.7\%$ at $h=0.04$.
At $h=0.2$, relative errors of our method in $F_{v_{x}^{4}}$ and $F_{v_{y}^{2}}$ remain below $1\%$ in magnitude at $0<t\le6$, while SBM shows about $5\%$ transient deviations in both moments.
Our method retains all-particle coupling in the drift and covariance and gives more accurate transient statistics at the larger step size, illustrating advantages for non-equilibrium relaxation problems.

\FloatBarrier

\section{Conclusion}
\label{sec:conclusion}

We have developed a fast conservative stochastic particle (FCSP) method for the spatially homogeneous Coulomb Landau equation. The method retains the contributions of all particle pairs to the drift and covariance of the finite-$N$ Langevin system at nearly linear computational cost while preserving the pathwise total momentum and kinetic energy.
The main observation is that a unified Ewald--PPPM evaluator for the drift and diffusion tensors can also be used for the fast covariance matrix–vector product action. This enables the efficient matrix-free Lanczos sampling of the correlated noise without assembling the full covariance matrix. A curvature-corrected rank-two Cayley update preserves the discrete conservation laws and achieves $\mathcal{O}(N \log N)$ complexity per step. First-order weak accuracy is obtained under the proper regularity assumptions and consistent sampling tolerances.

Numerical experiments simulate the relaxation of both the temperature and the velocity distribution. The method strictly preserves the pathwise total momentum and kinetic energy. 
Convergence studies show the first-order temporal accuracy and the $1/\sqrt{N}$ scaling of the error as the particle number $N$ increases. The measured computational cost per time step grows nearly linearly with $N$. In the beam-relaxation tests, the present method shows more accurate prediction of the transient redistribution of kinetic energy than the fixed-group and random-pairing methods.

While this work focuses on the homogeneous Landau equation, natural extensions include multispecies and spatially inhomogeneous systems, with the particle-in-cell \cite{Dawson_RMP_1983} method for Vlasov transport. A further direction is to adapt the fast solver to generalized Landau models \cite{Zhao_Lei_PRL_2025,Zhao_Lei_JCP_2026} with anisotropic, nonstationary collision kernels for plasma kinetics beyond the weakly coupled regime.

\appendix
\section{Radial Fourier multipliers and smooth truncation}
\label[appendix]{app:fourier-kernels}

Write the long-range kernels as $\bm{U}_{L}=a(u)\bm{Q}+b(u)\bm{P}$ and $\bm{K}_{L}=c(u)\widehat{\bm{u}}$, where $u=|\bm{u}|$, $\widehat{\bm{u}}=\bm{u}/u$, $\bm{P}=\widehat{\bm{u}}\widehat{\bm{u}}^{T}$, and $\bm{Q}=\bm{I}-\bm{P}$.
The radial coefficients are
\begin{equation}\label{eq:app-kernel-profiles}
	\begin{aligned}
		a(u)&=\frac{\erf(\mu u)}{u},
		\qquad
		b(u)=\frac{2\mu}{\sqrt{\pi}}e^{-\mu^{2}u^{2}}, \\
		c(u)&=\frac{4\mu}{\sqrt{\pi}u}e^{-\mu^{2}u^{2}}-\frac{2\erf(\mu u)}{u^{2}}.
	\end{aligned}
\end{equation}
At the origin, $a(0)=b(0)=2\mu/\sqrt{\pi}$ and $c(u)=-8\mu^{3}u/(3\sqrt{\pi})+\mathcal{O}(u^{3})$.
These expansions give smooth Cartesian extensions of both kernels.

For $\kappa=|\bm{k}|>0$ and $\widehat{\bm{k}}=\bm{k}/\kappa$, rotational symmetry reduces the Fourier transform to integrals over spheres, which gives the tapered tensor Fourier multiplier
\begin{equation}\label{eq:app-radial-U}
	\begin{aligned}
		\widehat{\bm{U}}_{\vartheta}(\bm{k})
		&=F_{\perp}(\kappa)(\bm{I}-\widehat{\bm{k}}\widehat{\bm{k}}^{T})
		+F_{\parallel}(\kappa)\widehat{\bm{k}}\widehat{\bm{k}}^{T}, \\
		F_{\perp}(\kappa)
		&=\frac{4\pi}{3}\int_{0}^{R_{1}}u^{2}\vartheta(u)
		\left[(2a+b)j_{0}+(b-a)j_{2}\right]\dd u, \\
		F_{\parallel}(\kappa)
		&=\frac{4\pi}{3}\int_{0}^{R_{1}}u^{2}\vartheta(u)
		\left[(2a+b)j_{0}+2(a-b)j_{2}\right]\dd u,
	\end{aligned}
\end{equation}
where $a=a(u)$, $b=b(u)$, and $j_{\ell}=j_{\ell}(\kappa u)$ is the spherical Bessel function of the first kind of order $\ell$.
Similarly,
\begin{equation}\label{eq:app-radial-K}
	\widehat{\bm{K}}_{\vartheta}(\bm{k})
	=-4\pi\ii\widehat{\bm{k}}
	\int_{0}^{R_{1}}u^{2}\vartheta(u)c(u)j_{1}(\kappa u)\dd u.
\end{equation}
The values $j_{0}(0)=1$ and $j_{1}(0)=j_{2}(0)=0$ give
\begin{equation}\label{eq:app-zero-modes}
	\widehat{\bm{U}}_{\vartheta}(\bm{0})
	=\frac{4\pi}{3}\bm{I}\int_{0}^{R_{1}}u^{2}\vartheta(u)(2a(u)+b(u))\dd u,
	\qquad
	\widehat{\bm{K}}_{\vartheta}(\bm{0})=\bm{0}.
\end{equation}

We next justify the Fourier tail used in the main error estimate.
For fixed $\mu$, $R_{0}$, $R_{1}$, and $S$, the Gevrey-order-two cutoff gives constants $A,B>0$ such that
\begin{equation}\label{eq:app-gevrey-derivative}
	\|\partial_{\bm{e}}^{m}G_{\vartheta}\|_{L^{1}(\mathbb{R}^{3})}
	\le AB^{m}(m!)^{2},
	\qquad
	|\bm{e}|=1,
	\qquad
	m\ge0.
\end{equation}

For $\bm{e}=\bm{k}/|\bm{k}|$, integration by parts $m$ times gives $\|\widehat{G}_{\vartheta}(\bm{k})\|\le A B^{m}(m!)^{2}|\bm{k}|^{-m}$.
Choosing $m$ proportional to $\sqrt{|\bm{k}|/B}$ and applying Stirling's estimate yields stretched-exponential decay.
Summing over the Fourier lattice gives
\begin{equation}\label{eq:app-gevrey-tail}
	\|\widehat{G}_{\vartheta}(\bm{k})\| \le Ce^{-c\sqrt{|\bm{k}|}},
	\qquad
	\frac{1}{S^{3}} \sum_{\bm{k}\in\mathcal{K}_{\infty}\setminus\mathcal{K}_{h}} \|\widehat{G}_{\vartheta}(\bm{k})\| \le C'e^{-c'\sqrt{k_{c}}},
\end{equation}
where $0<c'<c$ and the constants depend on the fixed kernel and padding parameters.

\section*{Data and code availability}
The source code of this paper is publicly available at
\url{https://github.com/ShiLinDou/Fast_Conservative_Particle_Landau}.

\section*{Acknowledgments}
The work is supported in part by the National Science Foundation under Grant DMS-2143739, the Department of Energy under grant
DOE-DESC0023164, and the ACCESS program through allocation MTH210005. 
The authors also acknowledge the support from the Institute for Cyber-Enabled Research at Michigan State University.

The authors used ChatGPT to assist with manuscript drafting, revision, and literature searches.
The authors assume responsibility for all content.

%\bibliographystyle{siamplain}
%\bibliography{references}

\end{document}